\documentclass[11pt]{amsart}
\usepackage[margin=1in]{geometry}
\usepackage{amssymb}
\usepackage{times}
\usepackage{color}
\usepackage[hidelinks]{hyperref}
\usepackage{amssymb}
\usepackage{amsfonts}
\usepackage{amsmath}
\usepackage{graphicx}
\usepackage{xcolor}
\usepackage{amsmath}
\usepackage{mathrsfs}
\usepackage{epsfig,color}
\usepackage{blindtext}
\usepackage{enumerate}
\usepackage{hyperref}
\usepackage{url}
\usepackage{bbm}
\usepackage{nicefrac,mathtools}
\usepackage{bm}   
\usepackage{tabularx}
\DeclareGraphicsExtensions{.pdf,.jpeg,.png}
\usepackage{epstopdf}
\usepackage{cancel} 
\usepackage[normalem]{ulem} 
\usepackage{verbatim} 
\usepackage{scalerel}
\usepackage{enumitem}

\usepackage{cases}

\usepackage{subcaption}
\usepackage{soul}

\usepackage{color}
\usepackage[msc-links, lite]{amsrefs}
\usepackage{geometry}
\usepackage{stackengine,scalerel}

\newtheorem{theorem}{Theorem}[section]

\newtheorem*{theoremA}{Theorem A}
\newtheorem*{theoremB}{Theorem B}
\newtheorem*{theoremC}{Theorem C}

\newtheorem{lemma}[theorem]{Lemma}
\newtheorem{corollary}[theorem]{Corollary}
\newtheorem{question}[theorem]{Question}

\theoremstyle{definition}
\newtheorem{definition}[theorem]{Definition}
\theoremstyle{remark}
\newtheorem{remark}[theorem]{Remark}

\numberwithin{equation}{section}

\newcommand{\mb}{\mathbb}
\newcommand{\mc}{\mathcal}

\newcommand{\eps}{\varepsilon}
\newcommand{\wti}{\widetilde}

\newcommand{\Id}{\mathrm{Id}}

\newcommand{\bd}{\partial}

\newcommand{\rom}[1]{\expandafter\romannumeral #1}
\newcommand{\Rom}[1]{\uppercase\expandafter{\romannumeral #1}}

\DeclareMathOperator{\Index}{index}

\newcommand{\tr}{\operatorname{tr}}
\newcommand{\Sym}{\operatorname{Sym}}
\newcommand{\diag}{\operatorname{diag}}
\newcommand{\Span}{\operatorname{Span}}

\title{Chern's Spherical Bernstein problem in odd dimensions}

\author{Ziyang Qin}
\address{Department of Mathematics, Cornell University, Ithaca, New York, 14853, United States}
\email{zq38@cornell.edu}

\author{Tongrui Wang}
\address{School of Mathematical Sciences, Shanghai Jiao Tong University, Minhang District, Shanghai 200240, China}
\email{wangtongrui@sjtu.edu.cn}

\author{Xin Zhou}
\address{Department of Mathematics, Cornell University, Ithaca, New York, 14853, United States}
\email{xinzhou@cornell.edu}

\begin{document}

\begin{abstract}
This is a report of an AI-discovered solution of S. S. Chern's Spherical Bernstein problem on the existence of non-equatorial embedded minimal hyperspheres in odd dimensional round spheres of dimension at least nine. Namely, for every odd dimension $n+1\ge 9$, it is shown that the round sphere $\mathbb{S}^{n+1}$ contains a smooth embedded minimal hypersurface diffeomorphic to $S^n$ that is not congruent to an equatorial $n$-sphere. Together with the work of Almgren, Calabi, Hsiang, and Tomter, this completely solves Chern's spherical Bernstein problem for every ambient dimension $n+1 \ge 3$. 

{The new non-equatorial examples are obtained by explicitly constructing certain almost minimal equivariant $n$-spheres and subsequently deforming them into minimal ones. The inequalities required for these {almost minimal} $n$-spheres are verified by computer {programs} in interval arithmetic, and the analytic deformation argument is checked in Lean~4.}
\end{abstract}

\maketitle

\section{Introduction}


In the unit round sphere $\mathbb{S}^{n+1}\subset\mathbb{R}^{n+2}$, a smooth minimal hypersurface $\Sigma^n$ is the intersection of a minimal hypercone $C(\Sigma)$ in $\mathbb{R}^{n+2}$ with $\mathbb{S}^{n+1}$. A great sphere, or equator, is the intersection of $\mathbb{S}^{n+1}$ with a hyperplane through the origin. It has long been asked whether the topology of $\Sigma$ alone determines the cone $C(\Sigma)$ up to congruence. Motivated by this, S. S. Chern asked the following question \cites{C1,C2}. Throughout the report, $S^n$ denotes a smooth manifold diffeomorphic to $\mathbb{S}^n$, while $\mathbb{S}^n$ denotes the unit round $n$-dimensional sphere.

\begin{question}[Spherical Bernstein Problem]
    Let $S^n$ be embedded as a  minimal hypersurface in $\mathbb{S}^{n+1}$. Is it (necessarily) an equator?
\end{question}

Using an orthogonal group action of $G_k=SO(3)\times O(k)$ on $\mathbb{S}^{k+5}$ and an isometric involution $\sigma$ defined in Section~2, the main theorem treats the odd ambient dimensions starting at nine.

\begin{theoremA}
For every even $k\ge4$, the round sphere $\mathbb{S}^{k+5}$ contains a smooth embedded minimal hypersurface diffeomorphic to $S^{k+4}$ that is not an equator. It is invariant under $G_k=SO(3)\times O(k)$, and the involution $\sigma$ exchanges the two components of its complement.
\end{theoremA}

Letting $n=k+4$, Theorem~A combined with the work of Almgren \cite{A}, Calabi \cite{Ca}, Hsiang \cites{H1,H2}, and Tomter \cite{T} settles the existence form of Chern's question for every ambient dimension $n+1\ge 4$.

\begin{corollary}
For every $n\ge3$ the round sphere $\mathbb{S}^{n+1}$ contains a smooth embedded minimal hypersurface diffeomorphic to $S^n$ that is not an equator. For $n=2$, every immersed minimal $2$-sphere in $\mathbb{S}^3$ is an equator.
\end{corollary}

Here are more historical remarks. As mentioned above, Chern posed the spherical Bernstein problem at Oberwolfach in 1969 \cite{C1} and as Problem~VI of his 1970 Nice ICM plenary address \cite{C2}*{p.~48}. 
The cone over a non-equatorial embedded closed minimal hypersurface $\Sigma^n\subset \mathbb{S}^{n+1}$ with $\Sigma$ diffeomorphic to $S^n$ is a non-planar minimal hypercone in $\mathbb{R}^{n+2}$ with an isolated singularity at the origin \cite{H2}*{p.~356}, \cite{HS}*{p.~224}. For $n=2$, Almgren \cite{A} and Calabi \cite{Ca} had proved that every minimal immersion of $S^2$ into $\mathbb{S}^3$ is an equator. Beginning in 1983, Hsiang constructed infinitely many mutually non-congruent embedded non-equatorial minimal hyperspheres in $\mathbb{S}^{n+1}$ for $n+1\in\{4,5,6\}$ \cite{H1} and {then} for $n+1\in\{4,5,6,7,8,10,12,14\}$ \cite{H2}*{Theorem~1}. Ferus and Karcher \cite{FK}*{Theorem~1} constructed non-rotational embedded examples in even ambient dimensions from Clifford isoparametric families. Hsiang and Sterling \cite{HS}*{Theorem~1} obtained embedded examples for further cohomogeneity-two actions, and Tomter \cite{T}*{Theorem~7} covered every even ambient dimension $n+1\ge 4$. Recently, Wang, Wang, and Zhou \cite{WWZ}*{Theorem~1.2} constructed an embedded non-equatorial minimal $3$-sphere in $\mathbb{S}^4$ by equivariant min-max theory. Section~\ref{S:index} compares the minimal hypersurfaces constructed in Theorem~A with the min-max construction in \cite{WWZ}.

Without the embeddedness requirement, Hsiang and Tomter \cite{HT}*{Main Theorem} constructed infinitely many mutually non-congruent minimal immersions of $S^n$ into $\mathbb{S}^{n+1}$ for every $n\ge 3$ from rank-two isoparametric foliations with two fixed points. For embedded spheres, they noted in 1987 that no non-equatorial minimal hypersphere was known in the odd ambient dimensions $n+1\ge 9$ \cite{HT}*{p.~201}.

The cohomogeneity of an isometric group action is the codimension of its principal orbits. The embedded constructions of Hsiang, Hsiang and Sterling, and Tomter use cohomogeneity-two group actions, and those of Ferus and Karcher use rank-two isoparametric foliations, including inhomogeneous ones. In both settings, an equivariant hypersurface, or a hypersurface leaf of the foliation, reduces to a curve in a two-dimensional quotient space or leaf space, and the minimal surface equation becomes an ordinary differential equation \cite{H2}*{{\S}2}, \cite{FK}*{{\S}3}, \cite{T}*{Theorem~1}. In ambient dimensions greater than seven, the embedded examples obtained by those constructions lie in even ambient dimensions \cite{HT}*{p.~201}. The action of $G_k$ on $\mathbb{S}^{k+5}$ used here has cohomogeneity three. On $\Sym_0(3,\mb R)\oplus\mb R$, identified with the symmetric $3\times3$ matrices as in Remark~\ref{Rem: Hsiang action}, $SO(3)$ acts by conjugation; Hsiang used this action in $\mb S^5$ \cite{H1}, \cite{H2}*{p.~352}. The factor $O(k)$ acting on $\mb R^k$ raises the cohomogeneity from two to three. An equivariant hypersurface corresponds to a surface in a three-dimensional quotient space, and the minimal surface equation becomes a partial differential equation in two variables.

\vspace{1em}

Section~\ref{S: the construction} first introduces the isometric action of $G_k=SO(3)\times O(k)$ on $\mb S^{k+5}\subset E_k=\Sym_0(3,\mb R)\oplus\mb R^k\oplus\mb R$, with points $(U,Z,T)$, and the orbit space $\mb S^{k+5}/G_k$. 
Then,using the explicit polynomial and spline data, certain $G_k$-invariant hyperspheres $M_k\subset\mathbb{S}^{k+5}$ are determined, which will be called {\em centers}. These spline data are specified separately for $k=4,6$, while for all even $k\geq 8$, they have a uniform construction where the spline controls are polynomials in $d=3/(k-1)$. Here, ``spline" is a standard concept in numerical analysis. In particular, a {\em spline in one variable} is a function that, for a finite set of points called {\em knots}, is a polynomial between consecutive knots and has continuous derivatives up to a fixed order across each knot \cite{dB}. It is a linear combination of B-splines, and its coefficients in this basis are called {\em controls}. A {\em spline in two variables} is a linear combination of products of splines in each variable. Figure~\ref{fig:orbit-space} shows the center $M_4$ in the orbit space.

The proof uses fourteen hypotheses on these centers, twelve on the family associated with $k\ge 8$, and one on each center for $k=4,6$. For the family with $k\ge 8$, they bound a rescaled mean curvature $F_d$ \eqref{eq:F_d}, defined in Section~\ref{S: the construction}, not the mean curvature itself. They give an embedded normal tube around each center and barriers near the $T$-axis $U=0$ and the spherical face $Z=0$ of the orbit space. They also give, for $G_k$-invariant functions which are also odd under the involution $\sigma$, a quadratic form with exactly two negative directions and a spectral gap around zero. The hypothesis on each center for $k=4,6$ contains bounds of the same kind.

The analytic part of the proof deforms the centers into minimal hypersurfaces.

\begin{theoremB}
For any family $\{M_k\}_{k\ge 8}$ and centers $M_4$, $M_6$ of the form in Section~\ref{S: the construction} satisfying the fourteen hypotheses, the conclusion of Theorem~A holds for every even $k\ge 4$.
\end{theoremB}

Theorem~B is proved by solving the minimal surface equation for equivariant graphs, and the proof is verified in Lean~4 with Mathlib (Section~\ref{S:formalization}).

The computational part verifies the hypotheses for the explicit centers.

\begin{theoremC}
The explicit data of Section~\ref{S: the construction} satisfy the fourteen hypotheses.
\end{theoremC}

Theorem~C is proved by computer programs in exact rational arithmetic and interval arithmetic, together with analytic arguments. Interval arithmetic, a standard tool of computer-assisted proofs \cite{Tu}, encloses each real quantity in an interval with dyadic rational endpoints and rounds every endpoint outward, so that each computed interval contains the exact value.

Theorems~B and~C give Theorem~A. Lean does not check the computations behind Theorem~C, nor the correspondence between the inequalities checked by the programs and the hypotheses of Theorem~B. The programs, the Lean formalization, and a natural-language exposition of the proof for all even $k\ge 4$ (\href{https://github.com/qinz1yang/SphericalBernstein/blob/main/exposition/Cartan.pdf}{Link}) are in the repository
\[\text{\url{https://github.com/qinz1yang/SphericalBernstein}.}\]


\section{The construction of the centers}\label{S: the construction}

For $k\ge 4$, consider the $(k+6)$-dimensional linear space 
\[E_k=\operatorname{Sym}_0(3,\mathbb{R})\oplus\mathbb{R}^k\oplus\mathbb{R},\] 
where $\operatorname{Sym}_0(3,\mathbb{R})$ is the five-dimensional linear space of real symmetric trace-free $3\times 3$ matrices (the same as $\mathbb{R}^5$).
Equip $E_k$ with the inner product
\[ \langle(U_1,Z_1,T_1), (U_2,Z_2,T_2)\rangle := \tr(U_1U_2) + Z_1\cdot Z_2+ T_1\cdot T_2, \]
and the induced norm
\[ |(U,Z,T)|^2:= \left(\sum_{1\leq i,j\leq 3} U_{ij}^2 \right) + |Z|^2 + T^2, \]
where $U,U_i\in \Sym_0(3,\mb R)$, $Z,Z_i\in \mb R^k$, $T,T_i\in\mb R$, and $i\in \{1,2\}$. 
Let 
\[\mb S^{k+5}\subset E_k\] 
be the unit sphere. 
Then the group $G_k=SO(3)\times O(k)$ acts orthogonally on $E_k$ by 
\begin{align}\label{Eq: Gk action}
    (R,A)\cdot (U,Z,T):= (RUR^T, AZ, T),\qquad \forall (R,A)\in G_k,
\end{align}
where $(U,Z,T)\in E_k$. 
\begin{remark}\label{Rem: Hsiang action}
    Identify a quadratic form in three variables with its symmetric $3\times 3$ matrix $X$.
    The $SO(3)$-action on $\mb S^5\subset \mb R^6$ used by Hsiang in \cite{H1}, \cite{H2}*{p.~352}, is $X\mapsto RXR^T$ for $R\in SO(3)$.
    Write $X=U+\frac{T}{\sqrt 3}\Id$, with traceless part $U\in\Sym_0(3,\mb R)$ and scalar part $\frac{T}{\sqrt 3}\Id=\frac{\tr(X)}{3}\Id$.
    Then $\tr(X^2)=\tr(U^2)+T^2$, so $(U,T)\mapsto X$ is a linear isometry from $\Sym_0(3,\mb R)\oplus \mb R$ onto the symmetric $3\times 3$ matrices.
    It intertwines the $SO(3)$-action in \eqref{Eq: Gk action} with the one used by Hsiang in \cite{H1}.
\end{remark}
Additionally, we also have the isometric involution 
\begin{align}\label{Eq: Z2 action}
    \sigma: \mb S^{k+5}\to \mb S^{k+5},\qquad \sigma(U,Z,T)=(-U,Z,-T),
\end{align}
which commutes with $G_k$. 
Together, we obtain an isometric $G_k\times \mb Z_2$ action on $\mb S^{k+5}$. 

\begin{lemma}
    $S_0:=\{(U,Z,0)\in \mb S^{k+5}\}$ is the unique $G_k$-invariant equator in $\mb S^{k+5}$. 
\end{lemma}
\begin{proof}
    Given any equator $S\subset \mb S^{k+5}$, let $l=\{t\cdot (U_0,Z_0,T_0):t\in \mb R\}\subset E_k$ be the $1$-dimensional subspace that is orthogonal to $S$. 
    Since $G_k$ acts orthogonally on $E_k$, the $G_k$-invariance of the equator $S$ implies the $G_k$-invariance of $l$, which further indicates that $(RU_0R^T, A Z_0)\in\{(U_0,Z_0),(-U_0,-Z_0)\}$ for all $R\in SO(3)$ and $A\in SO(k)$. 
    Suppose $(U_0,Z_0)\neq0$ and write $(RU_0R^T,AZ_0)=\eps(R,A)(U_0,Z_0)$ with $\eps(R,A)\in\{1,-1\}$. The function $\eps$ is continuous on the connected group $SO(3)\times SO(k)$ and $\eps(\Id,\Id)=1$, so $RU_0R^T=U_0$ and $AZ_0=Z_0$ for all $R\in SO(3)$ and $A\in SO(k)$. The first identity says that $U_0$ commutes with every $R\in SO(3)$. Since $SO(3)$ acts irreducibly on $\mb R^3$, $U_0$ is a multiple of the identity matrix, and $U_0=0$ since $\tr(U_0)=0$. The second identity gives $Z_0=0$, since $k\ge 2$. This contradicts $(U_0,Z_0)\neq0$.
    Hence, $l=\{(0,\dots, 0, T):T\in \mb R\}$, and $S=S_0=\{(U,Z,0)\in \mb S^{k+5}\}$ is the unique $G_k$-invariant equator. 
\end{proof}

Next, we investigate the orbit space $\mb S^{k+5}/G_k$. 
Since $G_k$ acts trivially on the last coordinate $T\in \mb R$, $\mb S^{k+5}/G_k$ is the suspension of $S_0/G_k$ along the $T$-axis. 
For any $(U,Z,0)\in S_0$, the matrix $U\in \Sym_0(3,\mb R)$ can be diagonalized by the conjugation $RUR^T$ for some $R\in SO(3)$, and the $O(k)$-orbit of $Z\in \mb R^k$ is determined by its norm $|Z|$. 
Hence, there is a fundamental domain of the $G_k$-action on $S_0$ lying in the $2$-dimensional half-sphere
\[ \left\{(\diag(\lambda_1,\lambda_2,\lambda_3),(z,0^{(k-1)}),0)\in S_0:  \lambda_1^2+\lambda_2^2+\lambda_3^2+z^2=1,\lambda_1+\lambda_2+\lambda_3=0,z\geq 0 \right\}, \]
where $0^{(k-1)}$ denotes the origin in $\mb R^{k-1}$. 
Note that the conjugation can exchange the order of eigenvalues. 
Thus, by fixing the order of the eigenvalues as $\lambda_1\geq \lambda_2\geq \lambda_3$, the orbit space $S_0/G_k$ is identified with the fundamental domain of the $G_k$-action on $S_0$:
\begin{align*}
    \left\{(\diag(\lambda_1,\lambda_2,\lambda_3),(z,0^{(k-1)}),0)\in S_0:
    \begin{array}{l}
         \lambda_1^2+\lambda_2^2+\lambda_3^2+z^2=1,  \\
         \lambda_1+\lambda_2+\lambda_3=0,z\geq 0,\\
         \lambda_1\geq \lambda_2\geq \lambda_3
    \end{array}
    \right\},
\end{align*}
which is homeomorphic to a sector of angle $\pi/3$ in the unit disk. 
More precisely, we have the following parameterization of the orbit spaces. 

\begin{lemma}\label{Lem: quotient map}
    Let $\mc D:=\{(r\cos(\delta), r\sin(\delta)):r\in [0,1],\delta\in [-\frac{\pi}{6},\frac{\pi}{6}]\}$ be the sector of angle $\frac{\pi}{3}$ and radius $1$ in $\mb R^2$. 
    Then $S_0/G_k$ is homeomorphic to $\mc D$, and the quotient map $\Pi: S_0\to \mc D$ can be written as 
    \begin{align*}
        \Pi(U,Z,0)&:= \left(\frac{\lambda_1-\lambda_3}{\sqrt{2}}, -\frac{\sqrt 6}{2}\lambda_2 \right) \qquad \mbox{in the Cartesian $(x,y)$ coordinates of $\mc D$}
        \\
        &= \left( \sqrt{\tr(U^2)}, \frac{1}{3}\arcsin\left(\frac{\sqrt{6}\tr(U^3)}{r^3}\right) \right) \qquad \mbox{in the polar $(r,\delta)$ coordinates of $\mc D$}, 
    \end{align*}
    where $\lambda_1\geq \lambda_2\geq\lambda_3$ with $\sum_{i=1}^3\lambda_i=0$ are the eigenvalues of $U\in \Sym_0(3,\mb R)$. 
    Therefore, $\mb S^{k+5}/G_k$ is homeomorphic to a wedge in the unit $3$-ball of dihedral angle $\frac{\pi}{3}$ with the quotient map 
    \[ \Pi:\mb S^{k+5}\to \mb S^{k+5}/G_k,\qquad  \Pi(U,Z,T):= \left(\frac{\lambda_1-\lambda_3}{\sqrt{2}}, -\frac{\sqrt 6}{2}\lambda_2,T \right)\in \overline{\mb B}^3_1\subset \mb R^3. \]
\end{lemma}

\begin{proof}
    Consider the $2$-dimensional plane $V:=\{(a,b,c)\in \mb R^3:a+b+c=0\}$ with the orthonormal basis 
    \begin{align}\label{Eq: basis in the eigenvalues triples spaces}
        v_1=\frac{\left(1,0,-1  \right)}{\sqrt2},\qquad v_2=\frac{(1,-2,1)}{\sqrt 6}. 
    \end{align}
    Then, for any $(U,Z,0)\in S_0$, the eigenvalues $\lambda_1\geq \lambda_2\geq\lambda_3$ of $U$ uniquely determine a point in $V$ with coordinates $(x,y)$ with respect to the basis $\{v_1,v_2\}$, i.e. $(\lambda_1,\lambda_2,\lambda_3)=xv_1+yv_2$. 
    Hence,
    \[ 0\leq \lambda_1-\lambda_2 = \frac{x+\sqrt 3 y}{\sqrt 2}\qquad {\rm and}\qquad 0\leq \lambda_2-\lambda_3=\frac{x-\sqrt 3 y}{\sqrt 2}, \]
    which implies $x=\frac{\lambda_1-\lambda_3}{\sqrt{2}}$ and $y=-\frac{\sqrt 6}{2}\lambda_2$. 
    Since $1\geq \tr(U^2)=\sum_{i=1}^3\lambda_i^2=x^2+y^2$, we see that the point $(\lambda_1,\lambda_2,\lambda_3)$ lies in the unit disk of $V$. 
    Additionally, the order of the eigenvalues indicates $-x/\sqrt 3 \leq y\leq x/\sqrt 3$, i.e. $\arctan(\frac{y}{x})\in [-\frac{\pi}{6},\frac{\pi}{6}]$. 
    Hence, $(\lambda_1,\lambda_2,\lambda_3)$ lies in the sector with angle $\frac\pi 3$ in the unit disk of $V$, and the map $\Pi:S_0\to \mc D$ is well-defined. 

    Conversely, given $(x,y)\in \mc D$, we obtain the triple $(\lambda_1,\lambda_2,\lambda_3):=xv_1+yv_2$ with $\lambda_1\geq \lambda_2\geq \lambda_3$ and $\sum_{i=1}^3\lambda_i=0$, which determines a $G_k$-orbit in $S_0$ containing \[\left(\diag(\lambda_1,\lambda_2,\lambda_3), (\sqrt{1-x^2-y^2}, 0^{(k-1)}),0\right)\in \Sym_0(3,\mb R)\times \mb R^k\times \mb R.\] 
    Since the conjugations in $\Sym_0(3,\mb R)$ preserve the eigenvalues and the rotations in $\mb R^k$ preserve the norm, $\Pi$ is constant on $G_k$-orbits. Conversely, two matrices in $\Sym_0(3,\mb R)$ with the same eigenvalues are conjugate by some $R\in SO(3)$, and $O(k)$ acts transitively on each sphere $\{Z\in\mb R^k:|Z|=z\}$. Hence, $\Pi^{-1}(x,y)$ is exactly one $G_k$-orbit in $S_0$.  

    Under the polar coordinates $(r,\delta)$ of $\mc D$, we have $r^2=x^2+y^2=\sum_{i=1}^3\lambda_i^2=\tr(U^2)$, $x=r\cos(\delta)$, and $y=r\sin(\delta)$. 
    Additionally, since $\sum_{i=1}^3\lambda_i=0$, we have $\tr(U^3)=\sum_{i=1}^3\lambda_i^3=\lambda_1^3+\lambda_2^3+(-\lambda_1-\lambda_2)^3=3\lambda_1\lambda_2(-\lambda_1-\lambda_2)=3\lambda_1\lambda_2\lambda_3$. 
    Using $x=\frac{\lambda_1-\lambda_3}{\sqrt{2}}$ and $y=-\frac{\sqrt 6}{2}\lambda_2$, we conclude that $\lambda_2=-\frac{\sqrt{6}}{3}y$ and $\lambda_1\lambda_3=\frac{(\lambda_1+\lambda_3)^2}{4}- \frac{(\lambda_1-\lambda_3)^2}{4}= \frac{\lambda_2^2}{4}- \frac{(\lambda_1-\lambda_3)^2}{4}=\frac{y^2}{6}-\frac{x^2}{2}$. 
    Therefore, 
    \[ \sqrt 6 \tr(U^3)=3\sqrt 6 \lambda_1\lambda_2\lambda_3 = 3x^2y-y^3 = r^3(3\sin(\delta)-4\sin^3(\delta)) = r^3\sin(3\delta), \]
    and $\delta=\frac{1}{3}\arcsin(\frac{\sqrt 6 \tr(U^3)}{r^3})$. 
\end{proof}

\begin{figure}[ht]
\centering
\includegraphics[width=\textwidth]{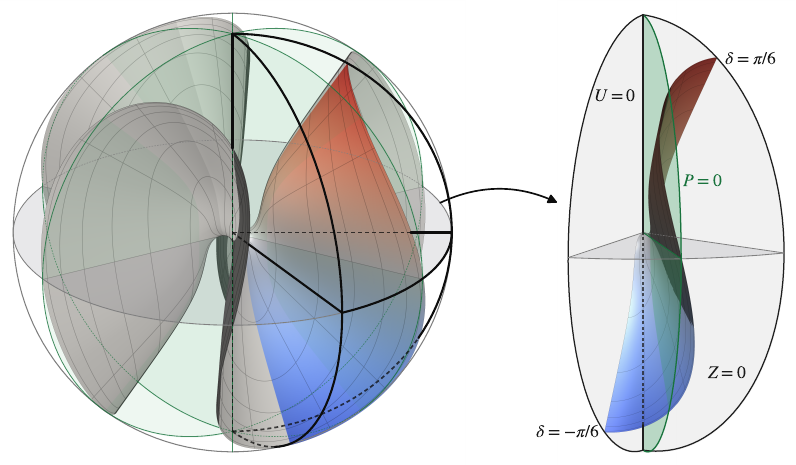}
\caption{The case $k=4$ under the quotient map $\Pi$, in the coordinates $(x,y,T)$ of the closed unit $3$-ball $\overline{\mb B}^3_1$. Left: the six wedges of dihedral angle $\frac{\pi}{3}$ obtained by exchanging the order of the eigenvalues $\lambda_1,\lambda_2,\lambda_3$; the wedge with $\lambda_1\geq\lambda_2\geq\lambda_3$ is colored and outlined. Right: this wedge, the orbit space $\mb S^{9}/G_4$. Its boundary consists of the half-disks $\delta=\pm\frac{\pi}{6}$, where $U$ has a repeated eigenvalue, which meet along the $T$-axis $U=0$, and the spherical face $Z=0$. The colored surface is $\Pi(M_4)$, red where $T>0$ and blue where $T<0$. The green half-disks are the image of the cone $\{P(U)=0\}$, and the gray region is the image of the equator $S_0$. By the natural language exposition for $\mb S^9$ (\href{https://github.com/qinz1yang/SphericalBernstein/blob/main/examples/S9.pdf}{Link}), the minimal hypersurface of Theorem~A for $k=4$ is a normal graph over $M_4$ of height at most $1/172800$.}
\label{fig:orbit-space}
\end{figure}

Figure~\ref{fig:orbit-space} shows the orbit space for $k=4$ together with the image of the center $M_4$ constructed below.

\begin{definition}
    Let $\mc C_k$ be the set of $G_k$-invariant $C^2$ embedded hypersurfaces $\Sigma$ in $\mb S^{k+5}$ so that $\Sigma$ separates $\mb S^{k+5}$ into two components exchanged by the involution $\sigma$. 
\end{definition}

\begin{remark}
    By \eqref{Eq: Z2 action} and Lemma \ref{Lem: quotient map}, the involution map $\sigma: \mb S^{k+5}\to\mb S^{k+5}$ reduces to the map $(x,y,T)\mapsto (x,-y,-T)$ in the orbit space $\mb S^{k+5}/G_k\cong\{(x,y,T)\in\overline{\mb B}_1^3: -x/\sqrt 3\leq y\leq x/\sqrt 3\}$, which is the half-turn around the $x$-axis.
    Hence $\sigma$ maps every $G_k$-orbit over the segment $\{(x,0,0):x\in [0,1]\}$ to itself.
    Each $G_k$-orbit is an orbit of the connected subgroup $SO(3)\times SO(k)$, so $G_k$ preserves each component of the complement of any $\Sigma\in\mc C_k$, while $\sigma$ exchanges them.
    Therefore every orbit over this segment lies in $\Sigma$, that is, $\Pi(\Sigma)$ contains the segment.
\end{remark}

\begin{definition}
    On $\Sym_0(3,\mb R)$, Cartan's isoparametric cubic $P:\Sym_0(3,\mb R)\to \mb R$ is defined by 
    \[P(U)=\sqrt{6}\operatorname{tr}(U^3),\qquad\forall U\in \Sym_0(3,\mb R),\]
    so that 
    \begin{itemize}
        \item[(i)] $P$ is an $SO(3)$-invariant function, i.e. $P(RUR^T)=P(U)$ for all $R\in SO(3)$;
        \item[(ii)] $P(-U)=-P(U)$;
        \item[(iii)] $P$ maps the unit sphere $\{U\in\Sym_0(3,\mb R): \tr(U^2)=1\}$ onto $[-1,1]$; indeed 
        \begin{align}\label{Eq: Cartan cubic in orbit space}
            P(U)=r^3\sin(3\delta) ,\qquad\forall U\in \Sym_0(3,\mb R) \textrm{ with } r:= \sqrt{\tr(U^2)},  
        \end{align}
        by the proof of the previous lemma, where, for $U\neq 0$, $\delta\in[-\frac{\pi}{6},\frac{\pi}{6}]$ is the polar angle of $\Pi(U/r,0,0)$.
    \end{itemize}
\end{definition}

For each even $k\ge 4$, the \emph{center} $M_k\in\mc C_k$ is an explicitly constructed, almost minimal, $C^{12}$ embedded hypersphere.

Specifically, set $m=k$ for $k=4,6$, and $m=1$ for $k\ge 8$. Let $\mb S^{m+5}\subset\Sym_0(3,\mb R)\oplus\mb R^m\oplus\mb R$ be the unit sphere, on which $\sigma$ acts by the formula \eqref{Eq: Z2 action}. 
The construction begins by equivariantly deforming the `source' equator $\{T=0\}\subset \mb S^{m+5}$ into a smooth embedded hypersphere $Q_0(\{T=0\})\subset \mb S^{m+5}$ invariant under $SO(3)\times O(m)$ and $\sigma$.
At a source point $(U,Z_0,0)$ put $s=|U|^2=1-|Z_0|^2$. We change the eigenvalues of $U$, keeping its eigenvectors and norm, by setting
\[
\wti U := \frac{\big(1-P(U)^2\Phi\big)U + \tfrac{1}{3}sP(U)\Phi\,\nabla P(U)}{\sqrt{1+P(U)^2(s^3-P(U)^2)\Phi^2}},\qquad \nabla P(U)=3\sqrt{6}\big(U^2-\tfrac{1}{3}s\,\Id\big),
\]
where $\Phi(s,P(U)^2)$ is an explicit smooth coefficient function.
Using an explicit radial profile function $a(s)$, we further lift $(\wti U,Z_0,0)$ to $(\wti U,Z_0, P(U)a(s))$ with height $P(U)a(s)$. Then, normalizing to unit length gives a map $Q_0$, equivariant under $SO(3)\times O(m)$ and $\sigma$, from the `source' hypersphere $\{T=0\}\subset \mb S^{m+5}$ to the `base' hypersphere $Q_0(\{T=0\})\subset \mb S^{m+5}$:
\[
Q_0(U,Z_0,0) = \frac{\big(\wti U,\, Z_0,\, P(U)a(s)\big)}{\sqrt{1+P(U)^2a(s)^2}} \in \mb S^{m+5}.
\]
One can also visualize the deformation $Q_0$ in the orbit space; write $P=P(U)$ and $a=a(s)$. 
To be exact, given any point $(r\cos \delta, r\sin\delta)$ in the $\frac{\pi}{3}$-sector $\{T=0\}/(SO(3)\times O(m))$, set
\[e(\delta):=\diag(\cos (\delta) v_1+\sin(\delta)v_2)\quad {\rm and}\quad e'(\delta):=\diag(-\sin(\delta)v_1+\cos(\delta)v_2),\]
where $v_1,v_2$ are given in \eqref{Eq: basis in the eigenvalues triples spaces}.
They form an orthonormal basis of the space of traceless diagonal matrices, and the diagonal entries of $re(\delta)$ are the eigenvalues $\lambda_1\geq\lambda_2\geq\lambda_3$ of Lemma~\ref{Lem: quotient map}.
Then for any source point $(U,Z_0,0)$ with $\Pi(U,Z_0,0)=(r\cos \delta, r\sin\delta)$, we can write $U=R\cdot re(\delta)\cdot R^T$ for some $R\in SO(3)$ so that $P(U)=P(re(\delta))$, and $R^T\nabla P(U) R=\nabla P(re(\delta))=3\sqrt{6}(r^2e(\delta)^2-\frac{r^2}{3}\Id)$ is a traceless diagonal matrix. 
Hence, $R^T\cdot\nabla P(U) \cdot R\in \Span\{e(\delta),e'(\delta)\}$. 
A direct computation using \eqref{Eq: Cartan cubic in orbit space} shows that 
\[ R^T\cdot \nabla P(U) \cdot R = \frac{\bd P(re(\delta))}{\bd r} e(\delta) + \frac{1}{r}\cdot\frac{\bd P(re(\delta))}{\bd \delta} e'(\delta) = \frac{3P}{r}e(\delta) + 3r^2\cos(3\delta) e'(\delta).  \]
After taking $q:=Pr^3\cos(3\delta)\Phi=P\sqrt{s^3-P^2}\Phi$ (cf. \eqref{Eq: Cartan cubic in orbit space}), we see that 
\begin{align*}
    \wti U &= \frac{U+P\Phi\left( \frac{s}{3}\nabla P-PU \right)}{\sqrt{1+q^2}}= R \cdot\frac{re(\delta)+ P\Phi r^4\cos(3\delta)e'(\delta)}{\sqrt{1+q^2}} \cdot R^T = R\cdot r\cdot\frac{e(\delta)+qe'(\delta)}{\sqrt{1+q^2}}\cdot R^T
    \\&= R\cdot r e(\delta + \arctan(q))\cdot R^T,
\end{align*}
which also implies that the deformation from $U$ to $\wti U$ only changes the eigenvalues, while preserving the chosen eigenvectors in $R$ and the Frobenius norm $r$.
Therefore, in the orbit space, the deformation from $\{T=0\}/(SO(3)\times O(m))$ to $Q_0(\{T=0\})/(SO(3)\times O(m))$ is to rotate the point $(r\cos(\delta),r\sin(\delta))=\Pi(U,Z_0,0)$ to $(r\cos(\delta+ \arctan(q)),r\sin(\delta+ \arctan(q)))$, and then move along its meridian to the point of height $T=\frac{Pa}{\sqrt{1+P^2a^2}}$, that is, of latitude $\arctan(Pa)$.

Let $N_0$ be the unit normal to $Q_0$ with $N_0=(0,0,1)$ at $U=0$, and $f$ an explicit $SO(3)\times O(m)$-invariant spline angle function with $f(-U,Z_0,0)=-f(U,Z_0,0)$, smooth off its simple interior knots and $C^{12}$ across them. Deforming $Q_0$ along $N_0$ using $f$ gives
\[
\Sigma_k = \big\{Q_0\cos f + N_0\sin f\big\} \subset \mb S^{m+5}.
\]
The coefficient $\Phi$, the radial profile $a(s)$ and the controls of $f$ are given by explicit formulas with dyadic coefficients. For $k=4,6$, they are in Section~1 of the expositions for $\mb S^9$ (\href{https://github.com/qinz1yang/SphericalBernstein/blob/main/examples/S9.pdf}{Link}) and $\mb S^{11}$ (\href{https://github.com/qinz1yang/SphericalBernstein/blob/main/examples/S11.pdf}{Link}), where $\Phi$ is written $F/s^3$ in the notation there. For $k\ge 8$, they are in Step~1 of the proof of Proposition~17 of the exposition for all even $k\ge 4$ (\href{https://github.com/qinz1yang/SphericalBernstein/blob/main/exposition/Cartan.pdf}{Link}), where $\Phi$ is written $b/s^3$ in the notation there. The data files are in the repository.
For $k=4,6$, define $M_k:=\Sigma_k$. For $k\ge 8$, take $\mb S^6_+=\{(U,z,T)\in\mb S^6:z\ge 0\}$ so that the hypersphere $\Sigma_k$ meets $\{z=0\}$ orthogonally. With $d=3/(k-1)$, the center is defined as
\[
M_k = \left\{\frac{(U,\,d^{-1/2}z\omega,\,T)}{\sqrt{1+(d^{-1}-1)z^2}} : (U,z,T)\in\Sigma_k\cap\mb S^6_+,\ \omega\in\mb S^{k-1}\right\} \subset \mb S^{k+5}.
\]
Since $f$ is invariant and $\sigma$ reverses $N_0$ and changes $f$ to $-f$, the hypersphere $M_k$ is invariant under $G_k$ and $\sigma$, and $\sigma$ reverses its unit normal. 

For $k=4,6$, the mean curvature of $M_k$ is small: $|H_{M_4}|\le 4\cdot 10^{-10}$ and $|H_{M_6}|\le 10^{-8}$. For $k\ge 8$, the rescaled mean curvature is the function $F_d$ on $\Sigma_k\cap\mb S^6_+$ defined by
\begin{equation}\label{eq:F_d}
   F_d = \frac{H_{M_k}}{(1-(1-d)N_z^2)^{-1/2}\sqrt{1+(d^{-1}-1)z^2}}, 
\end{equation}
at corresponding points of $M_k$ and $\Sigma_k\cap\mb S^6_+$, where $N_z$ is the $z$-component of the unit normal to $\Sigma_k$. For every even $k\ge 8$ it satisfies $|F_d|<2^{-31}$. The factor relating $F_d$ to $H_{M_k}$ is unbounded as $d\to 0$, so this does not give a bound on $H_{M_k}$ which is uniform in $k$. Solving the minimal surface equation for equivariant graphs from $M_k$ (after smoothing across the interior knots when $k\ge 8$) will yield a smooth minimal hypersurface in $\mc C_k$.

The construction divides into three parts: $k=4$, $k=6$, and the family of even $k\ge 8$. For $k=4$ and $k=6$ the \href{https://github.com/qinz1yang/SphericalBernstein/blob/main/examples/S9.pdf}{``exposition for $\mb S^9$"} and the \href{https://github.com/qinz1yang/SphericalBernstein/blob/main/examples/S11.pdf}{``exposition for $\mb S^{11}$"} give the centers by explicit formulas with dyadic coefficients. Each of them establishes finitely many geometric, mean curvature and spectral inequalities on $M_k$. 
For even $k\ge 8$ the spline controls of $\Sigma_k$ are polynomials of degree at most $30$ in $d$, interpolating dyadic values at thirty-one dyadic points.


\section{Outline of the proof}\label{S:outline of proof}

Theorem~B is proved by a continuity method in a parameter $\tau\in[0,1]$ to be described below. The starting hypersurface $\wti M_k$ is the center $M_k$ for $k=4,6$ (as in the exposition for $\mb S^9$ (\href{https://github.com/qinz1yang/SphericalBernstein/blob/main/examples/S9.pdf}{Link}) and the exposition for $\mb S^{11}$ (\href{https://github.com/qinz1yang/SphericalBernstein/blob/main/examples/S11.pdf}{Link})), and a smoothing of $M_k$ across its interior knots for even $k\ge 8$. Since $\wti M_k$ is only almost minimal, its mean curvature will be used as a prescribed forcing term{, multiplied by $1-\tau$}. That is, for $\tau\in[0,1]$ one solves
\begin{equation}\label{eq:forced}
H_\Sigma=(1-\tau)\,\Psi_k\quad\text{on }\Sigma
\end{equation}
for a graph $\Sigma\in\mc C_k$ over $\wti M_k$ inside a tube around $\wti M_k$; here $H_\Sigma$ is the mean curvature of $\Sigma$, and the forcing term $\Psi_k$ is a function in the tube, invariant under $G_k$, odd under $\sigma$, and equal to $H_{\wti M_k}$ on $\wti M_k$. Equation \eqref{eq:forced} is solved by $\Sigma=\wti M_k$ at $\tau=0$ and is the minimal surface equation at $\tau=1$. The set of $\tau$ for which \eqref{eq:forced} has a solution within explicit bounds on height and slope contains $0$, is open by the implicit function theorem, and is closed by a priori estimates, so it is all of $[0,1]$. The implicit function theorem is used here only qualitatively, to continue a solution to nearby $\tau$. Note that solving the minimal surface equation directly near $M_k$ would need a quantitative version, with explicit higher-derivative estimates for this quasilinear equation. {In} the continuity method, by contrast, only the spectral gap defined below and the bounds on height and slope need explicit values.

The normal speeds for deformations within $\mathcal{C}_k$ are $G_k$-invariant and odd under the involution $\sigma$. Such functions are called {\em signed functions}. Write $n=k+4$. For $k=4,6$ the energy inner product of signed functions $u,v$ on $M_k$ is
\[
\int_{M_k}\big(\langle\nabla u,\nabla v\rangle+(|A|^2+n)\,uv\big),
\]
where $A$ is the second fundamental form of $M_k$; for even $k\ge 8$ it is a weighted $H^1$ inner product adapted to the factor $d^{-1/2}$ in the definition of $M_k$ (Propositions~3 and~18 of the exposition for all even $k\ge 4$ (\href{https://github.com/qinz1yang/SphericalBernstein/blob/main/exposition/Cartan.pdf}{Link})). A bounded quadratic form on signed functions has spectral gap $\gamma>0$ if the self-adjoint operator associated with it in the energy inner product has no spectrum in $(-\gamma,\gamma)$. A form that differs from it by less than $\gamma$ in the energy norm is then nondegenerate and has the same number of negative directions. For $k=4,6$ the hypotheses give a spectral gap for the comparison quadratic form $\int_{M_k}(|\nabla u|^2-(|A|^2+n)u^2)$, which is the second variation formula of area of $M_k$ without its squared-mean-curvature term; for even $k\ge 8$ the hypotheses give a spectral gap for the second variation formula itself. In both cases the form has exactly two negative directions.

For even $k\ge 8$ the computer-verified inequalities hold with strict margins, so the geometric and forcing bounds and a spectral gap large enough for invertibility persist on the smoothing $\wti M_k$. Let $N$ be the unit normal of $\wti M_k$. A $C^2$ signed function $u$ on $\wti M_k$, called {\em the height}, defines a graph $\Sigma_u\in\mc C_k$ in the tube around $\wti M_k$. For $k=4,6$,
\[
\Sigma_u=\{x\cos u(x)+N(x)\sin u(x):x\in M_k\}.
\]
For even $k\ge 8$, each point $x\in\wti M_k$ is moved by the angle $u(x)$ along a great circle of the $5$-sphere of points of $\mb S^{k+5}$ with the same $Z$-coordinate as $x$, in the direction normal to the slice of $\wti M_k$ in that $5$-sphere (Proposition~11 of the exposition for all even $k\ge 4$). The {\em perturbed area functional with forcing term} at $\tau\in[0,1]$ is
\[
\mc A_\tau(u)=|\Sigma_u|+(1-\tau)\int_{\Omega_u}\Psi_k,
\]
where $|\Sigma_u|$ is the area of $\Sigma_u$, $\Omega_u$ is the region between $\wti M_k$ and $\Sigma_u$, counted with the sign of $u$, and $\Psi_k$ is the forcing term in \eqref{eq:forced}. By $G_k$- and $\sigma$-invariance, a graph that is stationary for $\mc A_\tau$ under signed variations is stationary under all variations, that is, $\Sigma=\Sigma_u$ solves \eqref{eq:forced}, where the mean curvature has the sign for which the first variation of area along $vN$ is $-\int Hv$. Within the bounds on height and slope, the second variation of $\mc A_\tau$ differs from the quadratic form of the previous paragraph by less than its spectral gap. The linearization is then invertible with negative index two, and the implicit function theorem implies openness of the continuity method.

Closeness is guaranteed by a priori estimates: every solution within the bounds on height and slope satisfies them with a strict margin. For $k=4,6$ this follows from equivariant estimates that turn the small forcing term into pointwise bounds inside the normal tube. For even $k\ge 8$ it follows from comparison and barrier estimates, uniformly in $d=3/(k-1)$ as $d\to0$. For each fixed $k$, elliptic regularity in local charts turns the bounds on height and slope into bounds on higher derivatives, so a limit of solutions is again a solution within the bounds, and the continuity method reaches $\tau=1$.

At $\tau=1$, the minimal graph is a smooth embedded hypersurface in $\mathcal{C}_k$ diffeomorphic to $S^{k+4}$, with $\sigma$ exchanging its two complementary domains. Since $S_0$ is the only $G_k$-invariant equator, it suffices to show that the minimal graph is not $S_0$. For $k=4$ and $k=6$, the base hypersphere $Q_0(\{T=0\})$ has height $T>3/\sqrt{13}$ at $Q_0(U,0,0)$, the image of the source point $(U,0,0)$ with $P(U)=1$, and the displacement bounds from the base hypersphere to $M_k$ and to the minimal graph keep this height positive. For even $k\ge 8$, the negative index two is preserved {throughout the continuity method}, so the minimal graph has a negative second variation of area in a signed direction, whereas every signed second variation of $S_0$ is nonnegative.

The fourteen hypotheses reduce to finitely many numerical inequalities, which are verified in interval arithmetic by computer programs in the repository. The comparison form for $k=4,6$ has spectral gap $1/64$, and the second variation formula of area for even $k\ge 8$ has spectral gap $1/256$. For even $k\ge 8$ the spline controls of $\Sigma_k$ are polynomials of degree at most $30$ in $d=3/(k-1)$, so the bounds on $F_d$ and its gradient are checked at $d=3/7,1/3,3/11,3/13$ and on the whole interval $[0,1/4]$, which contains $d$ corresponding to every even $k\ge 14$; on this interval, bounds at the $129$ Chebyshev points $(1-\cos(j\pi/128))/8$ are extended between them by bounds on a complex ellipse around $[0,1/4]$. The spectral gap is checked at the $189$ values $d=3/(k-1)$ with even $8\le k\le 384$ and on $128$ intervals covering $[0,1/128]$, which contains $d$ for every even $k\ge 386$.

\section{Index and equivariant min-max}\label{S:index}

This section compares the minimal hypersurfaces of Theorem~A with those obtained by equivariant min-max. Let $\Gamma_k\subset\mathbb{S}^{k+5}$ be the minimal graph obtained at $\tau=1$ in Section~\ref{S:outline of proof}, and put $n=k+4$. For a minimal hypersurface $\Sigma\subset\mathbb{S}^{n+1}$ with unit normal $N$ and second fundamental form $A$, the second variation of area along a normal deformation $uN$ is
\[
\mathrm{II}_\Sigma(u)=\int_\Sigma\big(|\nabla u|^2-(|A|^2+n)u^2\big).
\]
For $\Sigma\in\mathcal{C}_k$, the signed index of $\Sigma$, denoted by $\Index_{G_k\times\mb Z_2^\pm}(\Sigma)$, is the largest dimension of a space of signed functions (Section~\ref{S:outline of proof}) on which $\mathrm{II}_\Sigma$ is negative definite.

The next lemma computes this form on the equator.

\begin{lemma}
Every signed function $u$ on $S_0$ satisfies
\[
\int_{S_0}\big(|\nabla u|^2-nu^2\big)\ \ge\ (2n+6)\int_{S_0}u^2 .
\]
In particular, $S_0$ has signed index zero.
\end{lemma}

\begin{proof}
The equator $S_0$ is the unit sphere of $\Sym_0(3,\mathbb{R})\oplus\mathbb{R}^k$, isometric to $\mathbb{S}^n$, and the second fundamental form $A=0$ on $S_0\subset \mb S^{n+1}$. The involution $\sigma$ maps $(U,Z,0)$ to $(-U,Z,0)$ and reverses the normal $(0,0,1)$. Hence a signed function on $S_0$ is $G_k$-invariant and odd in $U$. The eigenfunctions of the Laplacian on $S_0$ are restrictions of homogeneous harmonic polynomials on $\Sym_0(3,\mathbb{R})\oplus\mathbb{R}^k$, and degree $\ell$ gives the eigenvalue $\ell(\ell+n-1)$. Each eigenspace is invariant under $G_k$ and $\sigma$, so it suffices to consider signed eigenfunctions. A constant odd in $U$ vanishes. A $G_k$-invariant linear form vanishes, since no nonzero matrix in $\Sym_0(3,\mathbb{R})$ is fixed by $SO(3)$ and no nonzero vector in $\mathbb{R}^k$ is fixed by $O(k)$. A $G_k$-invariant quadratic form odd in $U$ is, for fixed $Z$, an $SO(3)$-invariant linear form in $U$, so it vanishes too. Thus signed eigenfunctions have degree at least three and eigenvalue at least $3(n+2)$; Cartan's cubic $P(U)$ of Section~\ref{S: the construction}, which is harmonic, is one of them. The inequality follows from $3(n+2)-n=2n+6$.
\end{proof}

\begin{lemma}\label{Lem: index of Gamma}
    The minimal hypersphere $\Gamma_k$ has signed index $\Index_{G_k\times\mb Z_2^\pm}(\Gamma_k)=2$, and its second variation is nondegenerate on signed functions. Its Morse index is at least $n+4$.
\end{lemma}

\begin{proof}
At $\tau=1$ the {right side $(1-\tau)\Psi_k$ of \eqref{eq:forced}} vanishes, so the linearization of Section~\ref{S:outline of proof} at $\Gamma_k$ is its Jacobi operator on signed functions. Since this linearization stays invertible with negative index two {throughout the continuity method}, $\Gamma_k$ has signed index two and its second variation is nondegenerate on signed functions.

By the Codazzi equation and $H=0$, a minimal hypersurface of $\mathbb{S}^{n+1}$ satisfies $\Delta N=-|A|^2N$, so the functions $\langle N,\xi\rangle$ with $\xi\in E_k$ satisfy $J\langle N,\xi\rangle=n\langle N,\xi\rangle$ for the Jacobi operator $J=\Delta+|A|^2+n$, hence $\mathrm{II}_{\Gamma_k}(\langle N,\xi\rangle) = -n\int_{\Gamma_k}\langle N,\xi\rangle^2$. They span a space $W:=\{\langle N, \xi\rangle: \xi\in E_k\}$ of dimension $n+2$, because $\Gamma_k$ is not totally geodesic. The only $G_k$-invariant ones in $W$ are the multiples of $\langle N,(0,0,1)\rangle$, which is even under $\sigma$.
Averaging over $G_k$ and using this parity, every $w\in W$ is $L^2$-orthogonal to every signed function $u$, so the bilinear form of $\mathrm{II}_{\Gamma_k}$ satisfies $\mathrm{II}_{\Gamma_k}(u,w)=-\int_{\Gamma_k}u\,Jw=-n\int_{\Gamma_k}uw=0$.
Hence $\mathrm{II}_{\Gamma_k}$ is negative definite on the sum of $W$ and a two-dimensional space of signed functions on which it is negative definite. This sum has dimension $n+4$.
\end{proof}

Wang, Wang, and Zhou \cite{WWZ} construct a non-equatorial minimal hypersphere in $\mathbb{S}^4$ by min-max in a class analogous to $\mc C_k$. Their symmetry group $(S^1\rtimes\mathbb{Z}_4)/\mathbb{Z}_2$ contains an isometry exchanging the two sides of the hypersurfaces in their sweepouts \cite{WWZ}*{proof of Theorem~7.7}. The unique equator invariant under this group has least area in their class \cite{WWZ}*{Lemma~7.1 and (7.6)}. The sweepout is a one-parameter family that starts at this equator, and it is an Almgren--Pitts $1$-sweepout. Its width exceeds the area of the equator and is realized by a non-equatorial minimal hypersphere with multiplicity one \cite{WWZ}*{Lemma~7.6 and Theorem~7.7}.

The classical Morse theory suggests that a min-max critical point has index at most the number of parameters. Marques and Neves proved this for the support of the min-max varifold: on a closed manifold of dimension between $3$ and $7$, the width of a homotopy class of $p$-parameter families is realized by a stationary integral varifold whose support is a closed smooth embedded minimal hypersurface of index at most $p$ \cite{MN}*{Theorem~1.2}. This theorem has equivariant versions. Franz \cite{Franz} treats free boundary minimal surfaces in three-manifolds with boundary under finite groups of orientation-preserving isometries, and Wang \cite{WangT} treats compact Lie groups of isometries all of whose orbits have codimension between $3$ and $7$. However, these equivariant index bounds cannot be applied directly to the equivariant sweepouts here, since there are $G_k\times \langle\sigma\rangle$-orbits in $\mb S^{k+5}$ of codimension $> 7$ and the $G_k\times \langle\sigma\rangle$-invariant hypersurfaces in $\mc C_k$ are not locally $\langle\sigma\rangle$-boundary-type (cf. \cite{WWZ}*{Definition 2.12}). If an analogous  bound of signed index held for min-max in $\mc C_k$, then a one-parameter sweepout in $\mathcal{C}_k$ from $S_0$, as in \cite{WWZ}, would produce a minimal hypersurface of signed index at most one, which could not be the minimal hypersphere $\Gamma_k$ since $\Index_{G_k\times\mb Z_2^\pm}(\Gamma_k)=2$ by Lemma~\ref{Lem: index of Gamma}. 

\section{Formalization}\label{S:formalization}

Theorem~A is proved in Lean~4 (\texttt{v4.35.0-rc3}) with Mathlib (commit \texttt{c55e6e78}), conditional on fourteen hypotheses on the centers. The formal proof covers the analytic and geometric argument of Theorem~B: charts, Sobolev and elliptic estimates, prescribed mean curvature {continuity method}, spectral comparison by matrix inertia, embeddedness, and exclusion of equators.

The main formal theorem is universally quantified over data of the following form: one family of polynomial spline data for even $k\ge 8$ and two separate centers for $k=4$ and $k=6$. It assumes fourteen hypotheses, twelve on the family and one on each of the two separate centers. They are statements about real and complex quantities, such as integral bounds on complex ellipses, sign conditions on whole charts and matrix comparisons. From them, it proves for every even $k\ge 4$ the existence of a smooth embedding of $\mathbb{S}^{k+4}$ into $\mathbb{S}^{k+5}$. Its image has positive finite $(k+4)$-dimensional volume, and the first variation of its $(k+4)$-volume vanishes for every smooth deformation of the ambient sphere, that is, the image is minimal. The theorem also proves that the image is invariant under the $SO(3)\times O(k)$ group action, has the two connected components of its complement exchanged by the involution $\sigma$, and is not an equator. The proof depends only on Lean's three standard axioms, \texttt{propext}, \texttt{Classical.choice}, and \texttt{Quot.sound}. Lean does not check that the explicit data satisfy these hypotheses. The hypotheses are verified by the interval computations, together with some analytic identities (Theorem~C).

\section*{Use of AI}

AI systems were used throughout this work: in finding the construction and its proof, in writing the programs that verify the inequalities and the Lean formalization, and in preparing this report.

\end{document}